\documentclass[a4paper,10pt]{amsart}

\usepackage{amsmath}
\usepackage{amsthm}
\usepackage{amssymb}
\usepackage{amsfonts}
\usepackage{mathrsfs}  
\usepackage{enumitem} 
\usepackage{xcolor}
\usepackage[bookmarks=false,hyperindex,pdftex,colorlinks,citecolor=blue,urlcolor=cyan]{hyperref}
\usepackage[a4paper,lmargin=3cm,rmargin=3cm,tmargin=4cm,bmargin=4cm,marginparwidth=2.8cm,marginparsep=1mm]{geometry} 
\usepackage{soul}
\usepackage[all]{xy} 

\DeclareMathOperator{\lspan}{span}                          
\DeclareMathOperator{\supp}{supp}                           
\DeclareMathOperator{\rad}{rad}                             
\DeclareMathOperator{\Lip}{Lip}                             

\newcommand{\NN}{\mathbb{N}}                                
\newcommand{\ZZ}{\mathbb{Z}}                                
\newcommand{\RR}{\mathbb{R}}                                
\newcommand{\ep}{\varepsilon}

\newcommand{\abs}[1]{\left|{#1}\right|}                     
\newcommand{\pare}[1]{\left({#1}\right)}                    
\newcommand{\set}[1]{\left\{{#1}\right\}}                   
\newcommand{\norm}[1]{\left\|{#1}\right\|}                  
\newcommand{\duality}[1]{\left<{#1}\right>}                 
\newcommand{\cl}[1]{\overline{#1}}                          
\newcommand{\pconv}{\stackrel{p}{\longrightarrow}}          
\newcommand{\restrict}{\mathord{\upharpoonright}}           
\newcommand{\compl}{\stackrel{c}{\hookrightarrow}}          
\newcommand{\compls}{\stackrel{c}{\subset}}                 
\newcommand{\lipfree}[1]{\mathcal{F}({#1})}                 
\newcommand{\lipnorm}[1]{\norm{#1}_L}                       

\renewcommand{\leq}{\leqslant}
\renewcommand{\geq}{\geqslant}

\theoremstyle{plain}
\newtheorem{theorem}{Theorem}[section]
\newtheorem{lemma}[theorem]{Lemma}
\newtheorem{corollary}[theorem]{Corollary}
\newtheorem{proposition}[theorem]{Proposition}

\newtheorem*{claim*}{Claim}

\theoremstyle{definition}
\newtheorem*{definition*}{Definition}
\newtheorem{definition}[theorem]{Definition}
\newtheorem{example}[theorem]{Example}

\theoremstyle{remark}

\begin{document}
\title{Isomorphisms between Lipschitz and Lipschitz-free spaces}

\author[R. J. Aliaga]{Ram\'on J. Aliaga}
\address[R. J. Aliaga]{Instituto Universitario de Matem\'atica Pura y Aplicada,
Universitat Polit\`ecnica de Val\`encia,
Camino de Vera S/N,
46022 Valencia, Spain}
\email{ramon.aliaga@upv.es}

\begin{abstract}
We consider the isomorphic classification of Lipschitz and Lipschitz-free spaces, with focus on proofs of existence of isomorphisms, and provide a detailed introduction to the main ideas and techniques. Such results typically rely on Pelczynski's decomposition method, so one is naturally led to the study of infinite sums of Lipschitz(-free) spaces and of complementation relations between spaces, or equivalently, to the search for linear extension operators for Lipschitz functions. Some of the results we survey include: Kalton's annular decomposition theorem; Kaufmann's theorem that $\mathcal{F}(B_X)$ is isomorphic to $\mathcal{F}(X)$ for any Banach space $X$; the result by Candido, Cúth and Doucha that $\mathrm{Lip}_0(\mathbb{Z}^n)$ is isomorphic to $\mathrm{Lip}_0(\mathbb{R}^n)$; and the recent result that $\mathrm{Lip}_0(M)$ is isomorphic to $\mathrm{Lip}_0(\mathbb{R}^n)$ whenever $M\subset\mathbb{R}^n$ has positive measure.

This manuscript is an expository text containing no new research results, and corresponds to a series of lectures delivered at the Short-term Course in Lipschitz-free Spaces and Metric Geometry held at Westlake University, Hangzhou, on July 2026.
\end{abstract}

\subjclass[2020]{46B03, 46E15}

\keywords{Isomorphism, Lipschitz-free space, Lipschitz space, Kalton decomposition, porous set}

\maketitle

\section{Introduction and motivation}
\label{sec:intro}

This paper is intended as an introduction to the ongoing problem of isomorphic classification of Lipschitz and Lipschitz-free spaces, with focus on the main techniques used to prove positive results, i.e. to establish that the Lipschitz(-free) spaces over two different metric spaces are really isomorphic. We start by very briefly defining those spaces and fixing notation.

For the rest of the paper, $M$ will denote a metric space with metric $d$. We assume $M$ is \emph{pointed}, meaning simply that we have chosen a certain point of $M$ as a \emph{base point}; we will denote that point by $0$. The \emph{Lipschitz space} over $M$ is then defined as the Banach space
$$
\Lip_0(M) = \set{f:M\to\RR \,:\, \text{$f$ is Lipschitz and $f(0)=0$}}
$$
endowed with the norm given by the optimal Lipschitz constant, that is
$$
\lipnorm{f} = \sup\set{\frac{f(x)-f(y)}{d(x,y)} \,:\, x,y\in M,x\neq y} .
$$
For each $x\in M$, we consider the canonical evaluation functional $\delta(x)\in\Lip_0(M)^*$ that maps $f$ to $f(x)$. The \emph{Lipschitz-free space} over $M$ is then defined as the subspace
$$
\lipfree{M} = \cl{\lspan}\set{\delta(x) \,:\, x\in M}
$$
of $\Lip_0(M)^*$. As it turns out, $\lipfree{M}$ can be isometrically identified as a predual of $\Lip_0(M)$ (its only predual, in fact \cite{ACV}). The weak$^*$ topology induced by $\lipfree{M}$ on $\Lip_0(M)$ is easy to describe: on bounded subsets of $\Lip_0(M)$, it agrees with the topology of pointwise convergence.

We will not go into any more details of the properties of Lipschitz and Lipschitz-free spaces and will also not attempt to justify their importance: we assume that the reader will agree with us that these classes of Banach spaces have intrinsic interest and are worth studying. For a more comprehensive reference on their properties and applications we recommend \cite{Weaver2} and \cite{Godefroy_survey}.

As we will be dealing with isomorphic classes of Lipschitz(-free) spaces, we can make some assumptions on the underlying metric spaces. For instance, if $N$ is a dense subset of $M$ then every Lipschitz function on $N$ admits a unique extension to $M$ with the same Lipschitz constant, so $\Lip_0(N)$ can be identified with $\Lip_0(M)$. In particular, the Lipschitz space over $M$ is the same as the Lipschitz space over the completion of $M$. Consequently, we will usually assume that $M$ is complete. The choice of base point also does not change the isometric structure of $\Lip_0(M)$, so we will often not bother with selecting one specific base point. We will also usually limit our attention to infinite metric spaces, as Lipschitz spaces over finite spaces are finite-dimensional and their isomorphic classification entails no mystery. All of this applies to Lipschitz-free spaces, as well.

Our main goal will be finding isomorphism relations, so let us fix some notation regarding these relations. By an operator between Banach spaces we always mean a bounded linear operator. Given Banach spaces $X,Y$, we write $X\equiv Y$ if $X$ and $Y$ are (linearly) isometric, and $X\sim Y$ if $X$ and $Y$ are isomorphic; we say that they are $C$-isomorphic if there exists a surjective isomorphism $T:X\to Y$ with $\norm{T}\norm{T^{-1}}\leq C$, so ``$1$-isomorphic'' is synonymous with ``isometric''.

We tacitly use the following basic facts (see e.g. \cite{FHHMZ}, Section 3.11 and the associated exercises). If $X\sim Y$, then $X^*\sim Y^*$; more precisely, if $T:X\to Y$ is a surjective isomorphism, then the same holds for $T^*:Y^*\to X^*$. Conversely, if $T:X^*\to Y^*$ is a surjective isomorphism \textit{and an adjoint operator} then its preadjoint is an isomorphism $Y\to X$. Since $\norm{T}=\norm{T^*}$, the same holds for ``$C$-isomorphism'' and, in particular, ``isometry'' in place of ``isomorphism''. An operator $T:X^*\to Y^*$ is an adjoint operator if and only if it is weak$^*$-to-weak$^*$ continuous; this is equivalent to $T^*Y\subset X$ (as is easily seen by considering the functionals $T^*y=y\circ T\in X^{**}$) and we then have $T=(T^*\restrict_Y)^*$. Moreover, by the Banach-Dieudonn\'e theorem (sometimes called ``Krein-\v Smulyan theorem'' instead), $T$ is weak$^*$-continuous if and only if its restriction to the ball $T\restrict_{B_{X^*}}$ is weak$^*$-continuous.

Applying all of the above to the particular case of Lipschitz spaces, where the weak$^*$ topology on the ball is easy to handle, yields the following. These are very simple facts, but central enough to this paper that they deserve their own numbering. 

\begin{proposition}
\label{pr:isomorphism}
\hfill
\begin{enumerate}[label=\textup{(\alph*)}]
\item An operator $T:\Lip_0(M)\to X$ is weak$^*$ continuous if and only if it is pointwise continuous on $B_{\Lip_0(M)}$.
\item $\lipfree{M}\sim\lipfree{N}$ if and only if there exists an isomorphism $T:\Lip_0(M)\to\Lip_0(N)$ whose restriction to $B_{\Lip_0(M)}$ is pointwise-to-pointwise continuous.
\end{enumerate}
\end{proposition}

Here and hereafter, ``pointwise continuous'' is shorthand for ``continuous with respect to the topology of pointwise convergence''. Thus the condition in (b) means: if $(f_i)$ is a net in $B_{\Lip_0(M)}$ such that $f_i\pconv f$, then $Tf_i\pconv Tf$ (where $\pconv$ stands for pointwise convergence). In fact, by the main result of \cite{AP22}, something weaker is sufficient: it is enough that $Tf_i\pconv Tf$ whenever $(f_i)$ is a net in $B_{\Lip_0(M)}$ that converges pointwise \textit{and monotonically} to $f$.

Although easy, Proposition \ref{pr:isomorphism} is very useful when we want to establish isometry or isomorphism relations explicitly, using a closed formula, as this is usually much simpler for Lipschitz functions than for elements of Lipschitz-free spaces. For instance, it allows us to analyze the following simple relations between Lipschitz(-free) spaces without resorting to more advanced properties.

\begin{itemize}
\item Let $N\subset M$ contain $0$, and consider the restriction operator $R:\Lip_0(M)\to\Lip_0(N)$. $R$ is obviously pointwise-to-pointwise continuous, thus it admits a preadjoint $\iota:\lipfree{N}\to\lipfree{M}$. Moreover, by McShane's theorem \cite[Theorem 1.33]{Weaver2} every $f\in\Lip_0(N)$ can be extended to an element of $\Lip_0(M)$ with the same norm, so $R$ is a surjective quotient map. Hence, $\iota$ is an isometric embedding. We typically identify $\lipfree{N}$ with the subspace $\iota(\lipfree{N})=\cl{\lspan}\set{\delta(x):x\in N}$ of $\lipfree{M}$.

\item Suppose that a metric space $N$ is a rescaling of $M$; that is, there is a bijective \emph{dilation} $\varphi:M\to N$ with $d(\varphi(x),\varphi(y))=\theta\cdot d(x,y)$ for some fixed $\theta>0$. Consider the operator $T:\Lip_0(N)\to\Lip_0(M)$ given by $f\mapsto f\circ\varphi$. Then 
$$
\frac{\abs{Tf(x)-Tf(y)}}{d(x,y)} = \theta\cdot\frac{\abs{f(\varphi(x))-f(\varphi(y))}}{d(\varphi(x),\varphi(y))}
$$
for all $x\neq y\in M$, so $\lipnorm{Tf}=\theta\lipnorm{f}$. Since $\varphi$ is bijective, $T$ has an inverse $T^{-1}:f\mapsto f\circ\varphi^{-1}$, thus $\frac{1}{\theta}T$ is a surjective isometry. Moreover, $T$ is pointwise-to-pointwise continuous, so we conclude that $\lipfree{M}\equiv\lipfree{N}$: an explicit isometry is given by the preadjoint of $\frac{1}{\theta}T$, that maps $\delta(x)\in\lipfree{M}$ to $\frac{1}{\theta}\delta(\varphi(x))\in\lipfree{N}$.

\item More generally, suppose that $M$ and $N$ are bi-Lipschitz equivalent. That is, there exists a bijective mapping $\varphi:M\to N$ with
$$
\theta\cdot d(x,y)\leq d(\varphi(x),\varphi(y)) \leq \theta D\cdot d(x,y)
$$
for some fixed $\theta>0$, $D\geq 1$ ($D$ is then called the \emph{bi-Lipschitz distortion} between $M$ and $N$). Then the same mapping as above, $T:\Lip_0(N)\to\Lip_0(M)$ given by $Tf=f\circ\varphi$, is a $D$-isomorphism as the same computations now yield $\norm{T}\leq \theta D$ and $\norm{T^{-1}}\leq\frac{1}{\theta}$. Since $T$ is still pointwise-to-pointwise continuous, we conclude that $\lipfree{M}$ and $\lipfree{N}$ are $D$-isomorphic, with an isomorphism taking $\delta(x)$ to $\delta(\varphi(x))$.
\end{itemize}

Proposition \ref{pr:isomorphism} also helps in establishing explicit isometric identifications between certain Lipschitz-free spaces and classical Banach spaces. This includes the two most common infinite-dimensional examples:

\begin{example}
\label{ex:lipfree_N}
Let $M=\NN\cup\set{0}$ with the metric inherited from $\RR$, and consider the operator $T:\Lip_0(M)\rightarrow\ell_\infty$ given by $(Tf)_n=f(n)-f(n-1)$. It is clear that $\abs{f(n)-f(n-1)}\leq\lipnorm{f}$ for all $n\in\NN$, so $\norm{Tf}_\infty\leq\lipnorm{f}$. On the other hand, for any $\varepsilon>0$ there are $m<n$ in $\NN\cup\set{0}$ such that
$$
\lipnorm{f}-\varepsilon<\frac{\abs{f(n)-f(m)}}{n-m}\leq\max_{m<k\leq n}\abs{f(k)-f(k-1)}
$$
and therefore $\norm{Tf}_\infty>\lipnorm{f}-\varepsilon$. Thus $T$ is an isometry. Moreover, $T$ is surjective: given $(a_n)\in\ell_\infty$, the function $f$ defined by $f(0)=0$ and $f(n) = \sum_{k=1}^n a_k$ for $n\geq 1$ satisfies $\lipnorm{f}\leq\norm{(a_n)}_\infty$ and $Tf=(a_n)$. Therefore $\Lip_0(M)\equiv\ell_\infty$. Now note that, by definition, $T$ is pointwise-to-coordinatewise continuous; since the latter is the weak$^*$ topology on $B_{\ell_\infty}$, Proposition \ref{pr:isomorphism} implies that $\lipfree{M}\equiv\ell_1$. In fact, we can derive an explicit isometry as the preadjoint of $T$: it sends $\delta(n)\in\lipfree{M}$ to $(T^{-1})^*\delta(n)=\delta(n)\circ T^{-1}:(a_n)\mapsto \sum_{k=1}^na_k$, which corresponds to the sequence $(1,\stackrel{n}{\ldots},1,0,0,\ldots)\in\ell_1$.
\end{example}

\begin{example}
\label{ex:lipfree_R}
Let $M=[0,1]$ with the usual metric, and consider the operators
\begin{align*}
&T:L_\infty([0,1])\rightarrow\Lip_0(M) \quad,\quad &&(Tf)(x)=\int_0^x f(t)\,dt \\
&S:\Lip_0([0,1])\rightarrow L_\infty([0,1]) \quad,\quad &&Sf=f'
\end{align*}
By Rademacher's theorem and the fundamental theorem of calculus, both $T$ and $S$ are well-defined, non-expansive, and inverses of each other, hence both are surjective isometries and we conclude $\Lip_0(M)\equiv L_\infty$. Moreover, if $(f_i)$ is a net in $B_{L_\infty}$ converging weak$^*$ to $f$, then for any $x\in [0,1]$
$$
\lim_i Tf_i(x) = \lim_i \int_0^x f_i(t)\,dt = \lim_i \duality{f_i,\chi_{[0,x]}} = \duality{f,\chi_{[0,x]}} = \int_0^x f(t)\,dt = Tf(x)
$$
as the characteristic function $\chi_{[0,x]}$ belongs to the predual $L_1$. Thus $T$ is weak$^*$-to-pointwise continuous and therefore an adjoint operator, so $\lipfree{M}\equiv L_1$, with an isometry that sends $\delta(x)$ to $T^*\delta(x)=\delta(x)\circ T:f\mapsto \int_0^x f(t)\,dt$, corresponding to the function $\chi_{[0,x]}\in L_1$.
\end{example}

These provide examples of metric spaces whose Lipschitz spaces $\ell_\infty,L_\infty$ are isomorphic but whose Lipschitz-free spaces $\ell_1,L_1$ are not, a situation that will be generalized in Theorem \ref{th:aliaga ccd} below. Thus pointwise continuity really is necessary in Proposition \ref{pr:isomorphism}.

In fact, Lipschitz and Lipschitz-free spaces over subsets of $\RR$ like those above are completely characterized, even isometrically. This is achieved in Godard's paper \cite{Godard} where, moreover, explicit isometries are given (or can be easily deduced), which look very much that those above or a combination of both. Here, $\lambda$ denotes Lebesgue measure.

\begin{theorem}[Godard]
\label{th:godard}
Let $M$ be an infinite closed subset of $\RR$. Then:
\begin{itemize}
\item If $\lambda(M)=0$ then $\lipfree{M}\equiv\ell_1$.
\item If $\lambda(M)>0$ then $\lipfree{M}\sim L_1$. More precisely, $\lipfree{M}\equiv L_1\oplus_1\ell_1^{n-1}$ where $n$ is the number of connected components of $M$ (with the convention $\ell_1^\infty=\ell_1$).
\end{itemize}
In any case, $\Lip_0(M)\sim\ell_\infty$.
\end{theorem}

Thus, the isomorphic classification of Lipschitz and Lipschitz-free spaces over $1$-dimensional sets is complete: there exist exactly one (infinite-dimensional) isomorphic class for Lipschitz spaces and two for Lipschitz-free spaces, and the geometric criterion that distinguishes between them is whether the (closure of the) metric space is Lebesgue null or not.

The most natural follow-up question is then: what is the situation for higher dimensions? It is perhaps surprising that, already for subsets of $\RR^2$, the classification is far for complete. The strongest results in this direction, by far, are the \textit{negative} results due to Naor and Schechtman in \cite{NaorSchechtman} (for a more accessible proof with a better bound, see the recent paper \cite{GartlandOstrovskii} by Gartland and Ostrovskii).

\begin{theorem}[Naor, Schechtman]
\label{th:naor schechtman}
Let $M_n=\set{0,1,2,\ldots,n}^2\subset\RR^2$. Then $\lipfree{M_n}$ does not embed into $L_1$ with distortion less than a multiple of $(\log n)^{1/2}$.
\end{theorem}

\noindent Since the grids $M_n$ are all contained in $\ZZ^2$, it follows that $\lipfree{\ZZ^2}$ and $\lipfree{\RR^2}$ cannot be isomorphic to $\ell_1$ or $L_1$; in fact, one can also show that $\Lip_0(\ZZ^2)$ and $\Lip_0(\RR^2)$ cannot be isomorphic to $\ell_\infty$. The same holds for $\ZZ^n$ and $\RR^n$ for all $n\geq 2$.

This means that Lipschitz and Lipschitz-free spaces can distinguish between one-dimensional and two-dimensional sets. It is more surprising that the situation is unknown beyond dimension $2$.
The following is perhaps the most important open problem in Lipschitz(-free) space theory: Are $\lipfree{\RR^2}$ and $\lipfree{\RR^3}$ isomorphic? More generally, are $\lipfree{\RR^n}$ and $\lipfree{\RR^m}$ isomorphic for any pair of different values $n,m\geq 2$? The same question may be asked for $\ZZ^n$ in place of $\RR^n$, and for Lipschitz instead of Lipschitz-free spaces. All of those are open.

Negative results are much harder to obtain than positive results, so this introductory paper will focus on the ``easy'' positive results instead. The remainder of this document will be structured as follows. First, in Section \ref{sec:pelczynski} we will present our main tool for proving existence of non-explicit isomorphisms, the so-called Pe\l czy\'nski's decomposition method. Use of this method requires establishing relations between different spaces including complementation and infinite $\ell_p$ sums, so the next sections describe our main sources of such relations between Lipschitz(-free) spaces: extension operators in Section \ref{sec:extension}, and well-separated sets in Section \ref{sec:well separated}, respectively. The next three sections contain proofs and commentary on some of the main isomorphism theorems known so far. Section \ref{sec:kalton} deals with Kalton's decomposition theorems, that combine complementation and $\ell_1$ sums and are valid for any metric space. In Section \ref{sec:kaufmann} we prove Kaufmann's theorems on Lipschitz-free spaces over Banach spaces and their unit balls. Finally, in Section \ref{sec:Rn} we report on the recent results on Lipschitz spaces over non-porous subsets of $\RR^n$.

\section{Pe\l czy\'nski's decomposition method}
\label{sec:pelczynski}

Pe\l czy\'nski's decomposition method is one of the most common elementary tools for establishing the existence of non-explicit isomorphisms between different Banach spaces; that is, without providing an explicit construction or formula for the isomorphism.

Let us describe it in a general Banach space setting. Given a Banach space $X$, recall that an operator $P:X\to X$ is a \emph{projection} if $P\circ P=P$. If $Y$ is a subspace of $X$, then we write $Y\compls X$ when $Y$ is \emph{complemented} in $X$, meaning that there exists a projection $P:X\to X$ whose image is $Y$. Equivalently, $X$ is the direct sum of $Y$ and some other Banach space $Z$ (for instance, the kernel of $P$); we then write $X=Y\oplus Z$. If the projection $P$ has norm $\leq C$, we say that $Y$ is \emph{$C$-complemented}.

If $X,Y$ are (otherwise) unrelated Banach spaces, we write $Y\compl X$ if $Y$ is isomorphic to a complemented subspace of $X$; that is, if $X\sim Y\oplus Z$ for some Banach space $Z$. Note that this implies $Y^*\compl X^*$, as $X^*\sim (Y\oplus Z)^*\sim Y^*\oplus Z^*$. The relation $\compl$ is reflexive and transitive so, in order to prove that it is a partial order (on the isomorphism classes of Banach spaces), one would only need to check that it is also antisymmetric. However, that is not true: Gowers famously proved that there exist non-isomorphic $X,Y$ such that $X\compl Y$ and $Y\compl X$ \cite{Gowers96}.

Pe\l czy\'nski's theorem provides simple sufficient conditions under which this cannot happen and $\compl$ becomes a partial order. In the theorem, and for the rest of the paper, we denote by $\pare{\bigoplus_{i\in I}X_i}_{\ell_p}$ the $\ell_p$ sum of the family of Banach spaces $\set{X_i}$. If all $X_i$ are the same Banach space $X$ and the sum is countable, we denote it by $\pare{\bigoplus_{\NN}X}_{\ell_p}$ instead.

\begin{theorem}[Pe\l czy\'nski]
\label{th:pelczynski}
Let $X,Y$ be Banach spaces such that $X\compl Y$ and $Y\compl X$. Suppose moreover that one of the two following conditions hold.
\begin{enumerate}[label=\textup{(\roman*)}]
\item $X\sim\pare{\bigoplus_\NN X}_{\ell_p}$ for some $1\leq p\leq\infty$.
\item $X\sim X\oplus X$ and $Y\sim Y\oplus Y$.
\end{enumerate}
Then $X\sim Y$.
\end{theorem}

\begin{proof}
The theorem can be found in most textbooks on Banach space theory; see, for instance, \cite[Theorem 4.47]{FHHMZ}. We only show the proof for condition (i); the argument for condition (ii) is even simpler.

On one hand, $Y\compl X$ means that $X\sim Y\oplus Z$ for some Banach space $Z$. Denote by $\mathcal{X},\mathcal{Y},\mathcal{Z}$ the countable $\ell_p$ sums of $X,Y,Z$, respectively. Then
$$
X \sim \mathcal{X} \sim \mathcal{Y}\oplus\mathcal{Z} \sim Y \oplus \mathcal{Y}\oplus\mathcal{Z} \sim Y \oplus \mathcal{X} \sim Y\oplus X .
$$
On the other hand, $X\compl Y$ means that $Y\sim X\oplus W$ for some Banach space $W$. Therefore
$$
Y \sim W\oplus X \sim W\oplus\mathcal{X} \sim W\oplus X\oplus\mathcal{X} \sim Y\oplus\mathcal{X} \sim Y\oplus X .
$$
Thus $X\sim Y\oplus X\sim Y$.
\end{proof}

Pe\l czy\'nski's theorem (usually one speaks of Pe\l czy\'nski's \textit{method}) only provides \textit{positive} results: it allows us to prove that a given pair of Lipschitz, or Lipschitz-free, spaces are isomorphic. It is, in fact, the standard method for proving isomorphisms in this context whenever it is not possible (or practical) to describe an explicit isomorphism. Thus, in order to establish the existence of isomorphisms, we will focus on finding the following types of relations between Lipschitz(-free) spaces:
\begin{itemize}
\item Complementations: we need conditions on $M,N$ under which $\lipfree{M}\compl\lipfree{N}$ or $\Lip_0(M)\compl\Lip_0(N)$. In Section \ref{sec:extension}, we will provide conditions for the case $M\subset N$.
\item $\ell_p$ sums: in the examples from Section \ref{sec:intro}, we saw that the typical examples of Lipschitz-free spaces are $L_1$-type spaces, while Lipschitz spaces are $L_\infty$-type. This is a general fact and, consequently, we will usually take $p=1$ for sums of Lipschitz-free spaces and $p=\infty$ for sums of Lipschitz spaces. Section \ref{sec:well separated} will provide conditions under which a Lipschitz-free space can be decomposed as a sum of other Lipschitz-free spaces.
\end{itemize}

In relation to Pe\l czy\'nski's theorem, we should mention that there is no known example of an (infinite-dimensional) Lipschitz-free space that is not isomorphic to its countable $\ell_1$ sum. If it were the case that $\lipfree{M}$ is isomorphic to its $\ell_1$ sum (or even just to its square) for all infinite metric spaces $M$, it would follow by Theorem \ref{th:pelczynski} that $\compl$ is a partial order on the class of (isomorphism classes of) Lipschitz-free spaces. This question is also open in the weaker case of Lipschitz spaces (with $\ell_1$ sums replaced with $\ell_\infty$ sums) and, similarly, a positive answer would imply that $\compl$ is a partial order on that class.

Perhaps, the reason that no counterexample is known is that we can only reasonably deal with the complicated structure of a Lipschitz-free space when the underlying metric space is somehow regular. If we were to consider the Lipschitz-free space over a ``random'' or generic metric space, analyzing its structure would be difficult, but it would be more likely to not be isomorphic to its square or its $\ell_1$ sum. So maybe the best way to solve this problem in the negative would be an existential argument, without providing an explicit counterexample, along the lines of what is done in \cite{Smith26}.

\section{Extension operators}
\label{sec:extension}

The main requirement for application of Pe\l czy\'nski's theorem are complementation relations, so we start by looking for those in the context of Lipschitz(-free) spaces. We will focus on the case of subspaces $N\subset M$ and look for conditions under which $\lipfree{N}\compls\lipfree{M}$ or $\Lip_0(N)\compl\Lip_0(M)$ (note that $\Lip_0(N)$ is not a subspace of $\Lip_0(M)$, but a quotient instead). As it turns out, these properties are intimately related to the existence of extension operators for Lipschitz functions.

\begin{definition}
\label{def:extension operator}
Let $M$ be a pointed metric space and $N\subset M$ be a subset containing the base point. An operator $E:\Lip_0(N)\to\Lip_0(M)$ is called an \emph{extension operator} if $Ef$ is an extension of $f$ for all $f\in\Lip_0(N)$; that is, if $Ef(x)=f(x)$ for all $x\in N$.
\end{definition}

Compare this to the assertion of McShane's theorem: every $f\in\Lip_0(N)$ admits an extension $F\in\Lip_0(M)$ with the same Lipschitz constant. McShane's theorem is \textit{existential}: it merely claims the existence of an extension, and nothing more; in particular, it does not tell us how the extension $F$ varies as $f$ does. There do actually exist simple closed formulas defining $F$ in terms of $f$ (see e.g. the proof of \cite[Theorem 1.33]{Weaver2}), but these formulas involve taking pointwise maxima or minima; in particular, they are not linear on $f$. An extension operator, on the other hand, guarantees that $F=Ef$ varies \textit{linearly} with $f$, which is a much stronger property. This comes at a cost: we allow $E$ to have norm greater than $1$, that is, in this situation we allow the extension $Ef$ to have a Lipschitz constant greater than that of $f$. But this increase in Lipschitz norm must be bounded by some multiplicative constant, namely the norm of $E$.

Definition \ref{def:extension operator} requires $0\in N$ so that the Lipschitz space $\Lip_0(N)$ is properly defined, but one can give an equivalent (and perhaps more natural) definition of extension operators without referencing base points, so we will not be very careful about this issue. See e.g. \cite[Section 2]{AM26} for that equivalent definition and for a more detailed account of the contents of this section.

The following fact describes the relation between extension operators and complementability.

\begin{proposition}
\label{pr:extension operator}
Let $M$ be a pointed metric space and $N$ be a subset of $M$ containing $0$. Suppose that there exists an extension operator $E:\Lip_0(N)\to\Lip_0(M)$ with norm $C$.
\begin{enumerate}[label=\textup{(\alph*)}]
\item $\Lip_0(N)$ is $C$-isomorphic to a $C$-complemented subspace of $\Lip_0(M)$.
\item If $E$ is pointwise-to-pointwise continuous, then $\lipfree{N}$ is $C$-complemented in $\lipfree{M}$.
\end{enumerate}
\end{proposition}

Our argument for part (a) uses a very common procedure for proving complementation based on finding back-and-forth operators: we will use it several times throughout this paper. We state it as a lemma for further reference.

\begin{lemma}
\label{lm:projection}
Let $X,Y$ be Banach spaces. Suppose that there exist operators $T:X\to Y$ and $S:Y\to X$ such that $TS$ is the identity on $Y$. Then $S$ is an isomorphism onto $S(Y)$ and $ST$ is a projection from $X$ onto $S(Y)$. In particular, $Y\compl X$.
\end{lemma}

\begin{proof}
Set $P=ST:X\to X$. Then $P^2=(ST)(ST)=S(TS)T=ST=P$, so $P$ is a projection. Since $TS$ is the identity, $T$ must be surjective, therefore the range of $P$ is $P(X)=S(T(X))=S(Y)$. Finally, $S$ is an isomorphism from $Y$ onto $S(Y)$ as $\norm{y}=\norm{TSy}\leq\norm{T}\norm{Sy}$ for all $y\in Y$.
\end{proof}

\begin{proof}[Proof of Proposition \ref{pr:extension operator}]
For part (a), let $R:\Lip_0(M)\to\Lip_0(N)$ be the restriction operator $f\mapsto f\restrict_N$. Note that the composition $RE$ is the identity on $\Lip_0(N)$ (in fact, this is an equivalent way of stating that $E$ is an extension operator). Therefore, by Lemma \ref{lm:projection}, $ER$ is a projection from $\Lip_0(M)$ onto $E(\Lip_0(N))\sim\Lip_0(N)$. Since restriction cannot increase the Lipschitz constant, the operator $R$ has norm $1$, so the norms of the projection $ER$ and the isomorphism $E$ are both bounded by $C$.

For part (b), note that $E$ is an adjoint operator by Proposition \ref{pr:isomorphism}. Let $P:\lipfree{M}\to\lipfree{N}$ be its preadjoint, and fix $x\in N$. Then $P$ maps $\delta(x)$ to a functional such that, for every $f\in\Lip_0(N)$
$$
\duality{f,P\delta(x)} = \duality{Ef,\delta(x)} = Ef(x) = f(x) = \duality{f,\delta(x)} .
$$
That is, $P\delta(x)=\delta(x)$. Thus $P$ is the identity on the subspace generated by all $\delta(x)$ for $x\in N$, that is, on $\lipfree{N}$. In particular, $P$ is surjective, and hence a projection onto $\lipfree{N}$. Moreover, its norm is the same as that of its adjoint $E$.
\end{proof}

In fact, the converse of (b) also holds: if there exists a projection $P:\lipfree{M}\to\lipfree{N}$, then $P^*:\Lip_0(N)\to\Lip_0(M)$ is an extension operator as, for all $f\in\Lip_0(N)$ and $x\in N$,
$$
(P^*f)(x) = \duality{P^*f,\delta(x)} = \duality{f,P\delta(x)} = \duality{f,\delta(x)} = f(x) .
$$
Thus complementation of Lipschitz-free subspaces is equivalent to the existence of pointwise continuous extension operators.

The natural question is then: when do extension operators exist? One could perhaps na\"ively expect them to exist in all situations, as simple examples suggest that this is the case. As a matter of fact, they do not: for instance, in \cite{Naor15} Naor constructs an infinite-dimensional Banach space $X$ and a net $N\subset X$ such that there is no extension operator $\Lip_0(N)\to\Lip_0(X)$ (this is not stated explicitly in Naor's paper, but follows by combining its main theorem with e.g. \cite[Fact 2.3(c)]{AM26}).

We give two sufficient conditions under which extension operators exist. The first one shows that infinite dimension is necessary for Naor's example.

\begin{proposition}
\label{pr:finite dimension}
Suppose that $M$ is a subset of a finite-dimensional Banach space. Then, for every $N\subset M$, there exists a pointwise continuous extension operator $E:\Lip_0(N)\to\Lip_0(M)$.
\end{proposition}

In fact, it is enough that $N$ is a subset of some finite-dimensional space: it automatically admits extension operators to any superset $M$ regardless of its dimensionality (we say that extension is \emph{absolute}). Moreover, $\norm{E}$ can be bounded by a constant that depends only on the dimension. We omit the proof of this fact as it exceeds the scope of this paper. While (a more general version of) the result is due to Lee and Naor \cite{LN05}, the interested reader is referred instead to the self-contained elementary proof in \cite[Section 4]{BDMS}, where it is shown that there exists an extension operator of the form
$$
Ef(x) = \int_N f(t)\varphi\pare{\frac{d(x,t)}{d(x,N)}}\,dt
$$
for a suitable smooth function $\varphi$.

The second sufficient condition we provide is not absolute: it depends on both $M$ and $N$. Recall that a mapping $r:M\to M$ is a \emph{retraction} if $r\circ r=r$ (thus retractions are ``nonlinear projections''). A subset $N\subset M$ is a \emph{Lipschitz retract} of $M$ if there exists a Lipschitz retraction $r:M\to M$ whose image is $N$.

\begin{proposition}
\label{pr:retraction}
If $N$ is a $C$-Lipschitz retract of $M$ then there exists a pointwise continuous extension operator $E:\Lip_0(N)\to\Lip_0(M)$ with $\norm{E}\leq C$.
\end{proposition}

The proof is extremely simple: if $r:M\to N$ is a $C$-Lipschitz retraction, then $Ef = f\circ r$ is the desired extension operator. Indeed, $Ef(x)=f(r(x))=f(x)$ for all $x\in N$, and $\lipnorm{Ef}=\lipnorm{f\circ r}\leq C\lipnorm{f}$ so $\norm{E}\leq C$.

We will need the following simple consequence of Proposition \ref{pr:retraction}.

\begin{lemma}
\label{lm:remove one point}
Let $M$ be a metric space and $x_0\in M$. Then $\lipfree{M\setminus\set{x_0}}$ is a $(2+\ep)$-complemented subspace of $\lipfree{M}$ for every $\ep>0$.
\end{lemma}

\begin{proof}
Set $M_0=M\setminus\set{x_0}$. If $x_0$ is not isolated then $x_0\in\cl{M_0}$, so $\lipfree{M_0}=\lipfree{M}$ and the result is trivial. Assume otherwise and let $D=d(x_0,M_0)>0$. Fix $\ep>0$ and pick $y_0\in M_0$ such that $d(x_0,y_0)\leq (1+\ep)D$. Consider the following mapping $r:M\to M$:
$$
r(x) = \begin{cases}
x &\text{, if $x\neq x_0$} \\
y_0 &\text{, if $x=x_0$}
\end{cases} .
$$
Clearly, $r$ is a retraction onto $M_0$. Moreover, for any $x\in M_0$ we have
$$
d(r(x),r(x_0)) = d(x,y_0) \leq d(x,x_0) + d(x_0,y_0) \leq d(x,x_0) + (1+\ep)D \leq (2+\ep)d(x,x_0) .
$$
Thus $r$ is $(2+\ep)$-Lipschitz. The lemma now follows from Propositions \ref{pr:retraction} and \ref{pr:extension operator}.
\end{proof}

We refer the reader to \cite{AM26} for further sufficient conditions for the existence of extension operators.

\section{Well-separated sets and metric sums}
\label{sec:well separated}

After dealing with complementation relations, we will now consider the other ingredient needed for Pe\l czy\'nski's method: $\ell_p$ sums. More specifically, we will review conditions under which $\lipfree{M}$ can be decomposed as an $\ell_1$ sum of Lipschitz-free spaces over subsets of $M$. The following basic metric construction is the simplest situation where this is possible.

\begin{definition}
Let $\set{(M_i,d_i,0_i)}$ be a family of pointed metric spaces. Their \emph{metric sum} is a pointed metric space defined as the disjoint union $M=\set{0}\cup\bigcup_i (M_i\setminus\set{0_i})$, with base point $0$ and metric given by
$$
d(x,y) = \begin{cases}
0 &\text{, if $x=y=0$} \\
d_i(x,0_i) &\text{, if $y=0$ and $x\in M_i$} \\
d_i(x,y) &\text{, if $x,y\in M_i$} \\
d_i(x,0_i) + d_j(y,0_j) &\text{, if $x\in M_i,y\in M_j$ and $i\neq j$}
\end{cases} .
$$
\end{definition}

Informally, the metric sum of the $M_i$ is constructed by ``gluing all $M_i$'s together by their base points''. The distance between points in the same piece stays the same, and the distance between points in different pieces is obtained by passing through the common base point. We identify each $M_i$ with its isometric copy contained in $M$.

\begin{proposition}
\label{pr:metric sum}
If $M$ is the metric sum of the metric spaces $\set{M_i}$, then $\lipfree{M}\equiv\pare{\bigoplus_i\lipfree{M_i}}_{\ell_1}$. More precisely, the map $\Sigma:\pare{\bigoplus_i\lipfree{M_i}}_{\ell_1}\to\lipfree{M}$, $(\mu_i)\mapsto\sum_i\mu_i$ is a surjective isometry.
\end{proposition}

\begin{proof}
We will again define back-and-forth operators as in Lemma \ref{lm:projection}, namely
\begin{align*}
T:\Lip_0(M)\to\pare{\bigoplus_i\Lip_0(M_i)}_{\ell_\infty} \qquad&,\qquad Tf=(f\restrict_{M_i})_i \\
S:\pare{\bigoplus_i\Lip_0(M_i)}_{\ell_\infty}\to\Lip_0(M) \qquad&,\qquad S(f_i)\restrict_{M_i}=f_i
\end{align*}
In words, $Tf$ is the sequence of restrictions of $f$ to each $M_i$. Since $f\in\Lip_0(M)$ vanishes at the common base point, it is clear that this is a well-defined operator and that $\norm{T}\leq 1$ as restriction cannot increase the Lipschitz constant.

On the other hand, $S$ maps a sequence $(f_i)$ to a function $F$ obtained by gluing together all $f_i$, that is, $F$ is defined on $M_i$ as $f_i$. Since all $f_i$ vanish at the common base point, $F$ is well-defined. Let us check that $\norm{S}\leq 1$. Given $x,y\in M$, if $x,y$ belong to the same piece $M_i$ then
$$
\abs{F(x)-F(y)} = \abs{f_i(x)-f_i(y)} \leq \lipnorm{f_i}d(x,y) .
$$
Otherwise $x\in M_i$ and $y\in M_j$ for $i\neq j$, and we have
\begin{align*}
\abs{F(x)-F(y)} \leq \abs{F(x)}+\abs{F(y)} &= \abs{f_i(x)} + \abs{f_j(y)} \\
&\leq \lipnorm{f_i}d_i(x,0_i)+\lipnorm{f_j}d_j(y,0_j) \\
&\leq \max\set{\lipnorm{f_i},\lipnorm{f_j}}d(x,y) .
\end{align*}
Thus $\lipnorm{F}\leq\sup_i\lipnorm{f_i}$, which is what we claimed.

By the definition, it is clear that $T$ and $S$ are inverses of each other. Since they are both non-expansive, they must be surjective isometries. Moreover, both are obviously pointwise continuous, therefore they are adjoint operators by Proposition \ref{pr:isomorphism} and the isometry passes to the preduals as well.

Finally, let us check that $\Sigma$ is the preadjoint of $T$. Given $(\mu_i)\in\pare{\bigoplus_i\lipfree{M_i}}_{\ell_1}$ and $f\in\Lip_0(M)$,
$$
\duality{f,T^*(\mu_i)} = \duality{Tf,(\mu_i)} = \duality{(f\restrict_{M_i}),(\mu_i)} = \sum_i\duality{f\restrict_{M_i},\mu_i} .
$$
Now recall from Section \ref{sec:intro} that the isometric identification of $\lipfree{M_i}$ as a subspace of $\lipfree{M}$ is, in fact, the preadjoint of the restriction operator $f\mapsto f\restrict_{M_i}$. Thus $\duality{f\restrict_{M_i},\mu_i}=\duality{f,\mu_i}$, therefore
$$
\duality{f,T^*(\mu_i)} = \sum_i\duality{f,\mu_i} = \duality{f,\sum_i\mu_i}
$$
as the series $\sum_i\mu_i$ is absolutely convergent. Thus $T^*(\mu_i)=\Sigma(\mu_i)$ as claimed.
\end{proof}

Metric sums are a very useful method for constructing examples and counterexamples that contain certain given metric spaces as isometric subsets. The next sections will deal with an apparently different situation, where a metric space $M$ is given and we want to find a family of subsets suitable for decomposition of the Lipschitz-free space. In that context, the following notion will be more useful.

\begin{definition}
\label{def:well separated}
Let $\set{M_i}$ be a family of subsets of a metric space $M$. We say that the $M_i$ are \emph{well-separated} if there exist a finite constant $C\geq 1$ and a point $x_0\in M$ such that
\begin{equation}
\label{eq:well separated}
d(x,y) \leq d(x,x_0) + d(y,x_0) \leq C\cdot d(x,y)
\end{equation}
for $x,y$ belonging to different sets $M_i$.
\end{definition}

Note that, if $M_i$ are well-separated, then the different sets $M_i$ must be pairwise disjoint except for possibly the point $x_0$, as $x\in M_i\cap M_j$ implies $d(x,x)\leq 2d(x,x_0) \leq Cd(x,x)$. In fact, the presence of the point $x_0$ is irrelevant, as the condition for being well-separated does not change if $x_0$ is added or removed from some, or all, of the sets $M_i$.

The name ``well-separated sets'' comes from \cite{Aliaga26} (and it's not a very good one, as the sets do not even need to be disjoint!), but the notion is older and can be found in some way or other e.g. in \cite{Godard,HajekNovotny,Kalton,Kaufmann}.
The most important observation is that this definition admits a very simple reformulation in terms of metric sums: \textit{the family $\set{M_i}$ is well-separated (with anchor point $x_0$) if and only if the set $\bigcup_iM_i\cup\set{x_0}$ is bi-Lipschitz equivalent to the metric sum of the sets $M_i\cup\set{x_0}$ with base point $x_0$}. Indeed, if $x,y$ belong to different sets $M_i$, then the metric sum distance between them is $d_s(x,y)=d(x,x_0)+d(y,x_0)$, so \eqref{eq:well separated} states that $d(x,y)\leq d_s(x,y)\leq Cd(x,y)$. As we saw in Section \ref{sec:intro}, $C$-bi-Lipschitz equivalent metric spaces have $C$-isomorphic Lipschitz-free spaces, so we immediately obtain the following variation of Proposition \ref{pr:metric sum}.

\begin{proposition}
\label{pr:well separated}
Suppose that the subsets $\set{M_i}$ of $M$ are well-separated with respect to $x_0\in M$ and with constant $C$. Then
$$
\pare{\bigoplus_i\lipfree{M_i\cup\set{x_0}}}_{\ell_1} \sim \mathcal{F}\pare{\bigcup_i M_i\cup\set{x_0}}
$$
with isomorphism constant $C$. More precisely, the map $\Sigma:(\mu_i)\mapsto\sum_i\mu_i$ is a $C$-isomorphism mapping the left-hand side onto the right-hand side.
\end{proposition}

The appearance of the base point $x_0$ in Proposition \ref{pr:well separated} is often unwanted. It can be omitted most of the time, in particular when all Lipschitz-free spaces in the formula are infinite-dimensional, but we will not prove this fact. Instead, we will only prove one particular simplification that will be needed below, consisting in removing $x_0$ only from the left-hand side as follows.

\begin{corollary}
\label{cr:well separated 0}
Suppose that the subsets $\set{M_i}$ of $M$ are well-separated with respect to $x_0\in M$ and with constant $C$. Then, for every $\ep>0$,
$$
\pare{\bigoplus_i\lipfree{M_i}}_{\ell_1} \compl \mathcal{F}\pare{\bigcup_i M_i \cup\set{x_0}}
$$
with isomorphism constant $C$ and complementation constant $2C+\ep$.
\end{corollary}

\begin{proof}
By Lemma \ref{lm:remove one point}, we have $\lipfree{M_i}\compls\lipfree{M_i\cup\set{x_0}}$ for all $i$ with the same constant $2+\ep$. Therefore $\pare{\bigoplus_i\lipfree{M_i}}_{\ell_1}$ is $(2+\ep)$-complemented in $\pare{\bigoplus_i\lipfree{M_i\cup\set{x_0}}}_{\ell_1}$, and the result follows from Proposition \ref{pr:well separated}.
\end{proof}

We finish this section with a simple geometric criterion that guarantees that a family of sets is well-separated. It can be loosely described as being ``exponentially separated'', and will be sufficient for all constructions carried out in the remainder of the paper.

\begin{lemma}
\label{lm:exponential separation}
Let $(M_n)$ be a sequence of subsets of $M$. Suppose that there are $C>1$ and $x_0\in M$ such that, for every pair of points $x,y$ belonging to different sets $M_n$, we have either $d(x,x_0)\geq Cd(y,x_0)$ or $d(y,x_0)\geq Cd(x,x_0)$. Then the sets $M_n$ are well-separated with respect to $x_0$ with constant $\frac{C+1}{C-1}$.
\end{lemma}

\begin{proof}
If $d(x,x_0)\geq Cd(y,x_0)$ then
$$
d(x,x_0) + d(y,x_0) \leq \pare{1+\frac{1}{C}}d(x,x_0) \qquad\text{and}\qquad d(x,x_0) - d(y,x_0) \geq \pare{1-\frac{1}{C}}d(x,x_0) ,
$$
therefore
$$
d(x,x_0) + d(y,x_0) \leq \frac{1+\frac{1}{C}}{1-\frac{1}{C}}(d(x,x_0)-d(y,x_0)) \leq \frac{C+1}{C-1} d(x,y) .
$$
By symmetry, $d(y,x_0)\geq Cd(x,x_0)$ yields the same inequality.
\end{proof}

\section{Kalton's decomposition}
\label{sec:kalton}

The two previous sections have focused on elementary tools for dealing with complementations and $\ell_1$ sums, respectively. We now present and describe in detail a more advanced tool that combines both: an annular decomposition that is valid for any Lipschitz-free space. This decomposition was developed by Kalton in his seminal 2004 paper \cite{Kalton}, that contained what were probably the first structural tools in the theory, and has been widely used ever since. Theorem \ref{th:kalton decomposition operators}, Corollary \ref{cr:kalton decomposition rings} and Theorem \ref{th:kalton decomposition premium} are all commonly referred to as \textit{Kalton's decomposition theorem} (so, as with Pe\l czy\'nski, we should maybe speak of a \textit{method} rather than a \textit{theorem}).

We start by defining yet another auxiliary tool: Lipschitz weighting operators; we refer to \cite[Section 2]{APPP} for further general reference on them. Let $h$ be a real-valued function on $M$, and let $N$ be a subset of $M$. Then, to every function $f:N\to\RR$, we can assign a function $W_hf:M\to\RR$ given by
\begin{equation}
\label{eq:weighting operator}
W_hf(x) = \begin{cases}
f(x)h(x) &\text{, if $x\in N$} \\
0 &\text{, if $x\notin N$}
\end{cases} .
\end{equation}
In general, the resulting function is not necessarily Lipschitz (or even continuous), but under some simple restrictions we can guarantee that it is, and that this moreover defines a well-behaved operator.

\begin{lemma}
\label{lm:weighting operator}
Suppose that $h:M\to\RR$ is Lipschitz and has bounded support, and that $N$ contains the base point and the support of $h$. Then \eqref{eq:weighting operator} defines an adjoint operator $W_h:\Lip_0(N)\to\Lip_0(M)$ with $\norm{W_h}\leq\norm{h}_\infty+\norm{h}_L\cdot\rad(\supp(h))$.
\end{lemma}

Here and in what follows, we denote by $\rad(A)=\sup\set{d(x,0):x\in A}$ the \emph{radius} of $A\subset M$. It can be replaced with the diameter if the reader is more comfortable with that notion; this only affects some quantitative constants in the following arguments, but not the qualitative statements.

\begin{proof}
Set $S=\supp(h)$, and fix $f\in\Lip_0(N)$. Since $f(0)=0$, we have $W_hf(0)=0$. Now let us estimate the Lipschitz constant of $W_hf$. Let $x,y\in S$, then
\begin{align*}
\abs{W_hf(x)-W_hf(y)} &= \abs{f(x)h(x)-f(y)h(y)} \\
&\leq \abs{f(x)h(x)-f(x)h(y)}+\abs{f(x)h(y)-f(y)h(y)} \\
&\leq \abs{f(x)}\cdot\lipnorm{h}d(x,y)+\abs{h(y)}\cdot\lipnorm{f}d(x,y) \\
&\leq \lipnorm{f}d(x,0)\cdot\lipnorm{h}d(x,y)+\abs{h(y)}\cdot\lipnorm{f}d(x,y) \\
&\leq (\rad(S)\lipnorm{h}+\norm{h}_\infty)\lipnorm{f}d(x,y) .
\end{align*}
On the other hand, if $x\in S$ and $y\in M\setminus S$ then $y\notin N$, so
\begin{align*}
\abs{W_hf(x)-W_hf(y)} = \abs{f(x)h(x)} &= \abs{f(x)h(x)-f(x)h(y)} \\
&\leq \abs{f(x)}\cdot\lipnorm{h}d(x,y) \\
&\leq \rad(S)\lipnorm{h}\lipnorm{f}d(x,y) .
\end{align*}
And, of course, if $x,y\in M\setminus S$ then $W_hf(x)=W_hf(y)=0$. So we conclude that $W_hf\in\Lip_0(M)$ with
$$
\lipnorm{W_hf}\leq \pare{\rad(S)\lipnorm{h}+\norm{h}_\infty}\cdot\lipnorm{f} .
$$
Linearity of $W_h$ is obvious, so this proves that $W_h$ really is an operator with the claimed bound on its norm. The mapping $W_h$ is obviously pointwise continuous by its very definition \eqref{eq:weighting operator}, so $W_h$ is an adjoint operator by Proposition \ref{pr:isomorphism}. 
\end{proof}

Since $W_h$ is adjoint, it has a preadjoint $(W_h)_*=W_h^*\restrict_{\lipfree{M}}$ given by $\duality{f,(W_h)_*\mu}=\duality{fh,\mu}$ for $\mu\in\lipfree{M}$, $f\in\Lip_0(N)$, where $fh$ is understood in the sense of \eqref{eq:weighting operator} (i.e. it is the pointwise product where $f$ is defined, and $0$ elsewhere). We refer to both $W_h$ and $W_h^*$ as the \emph{weighting operators} associated to $h$. Note that we do not require that $h\in\Lip_0(M)$, that is, $h$ does not need to vanish at $0$. Also, there are other functions $h$ that yield valid weighting operators even if they do not fulfill the conditions in Lemma \ref{lm:weighting operator}; see, for instance, \cite[Section 2.2]{AP23}.

We now arrive at Kalton's results. They are based on decomposing $M$ as dyadic rings centered at the base point, of the form
$$
\mathcal{R}_k = \set{x\in M \,:\, 2^{k-1}\leq d(x,0)\leq 2^{k+1}} \cup \set{0}
$$
for $k\in\ZZ$. Note that the rings without base point $\mathcal{R}_k\setminus\set{0}$ form a cover of $M\setminus\set{0}$, and that they overlap finitely: the interior of $\mathcal{R}_k$ only intersects $\mathcal{R}_{k+1}$ and $\mathcal{R}_{k-1}$ (with this definition, points in the border with $d(x,0)=2^{k\pm 1}$ also intersect the border of rings $\mathcal{R}_{k\pm 2}$).

\begin{theorem}[Kalton]
\label{th:kalton decomposition operators}
There exist operators $T_k:\lipfree{M}\to\lipfree{\mathcal{R}_k}$, $k\in\ZZ$ and a universal constant $C<\infty$ such that, for every $\mu\in\lipfree{M}$,
\begin{equation}
\label{eq:kalton decomposition operators}
\sum_{k=-\infty}^\infty T_k\mu = \mu \qquad\text{and}\qquad \sum_{k=-\infty}^\infty \norm{T_k\mu} \leq C\norm{\mu} .
\end{equation}
\end{theorem}

The original construction of the decomposition is due to Kalton \cite[Lemma 4.2]{Kalton}. The one we describe here is a simplified one, first given in \cite{AP22}, that makes computations easier (in fact, Kalton's calculations for the constant $C$ given in \cite{Kalton} are wrong!). The argument provided below is slightly different from the original and yields a better constant $C$ than the proof in \cite{AP22}.

\begin{proof}
For each $k\in\ZZ$, consider the function $\Lambda_k\in\Lip_0(M)$ given by
$$
\Lambda_k(x) = \begin{cases}
0 &\text{, if } d(x,0)\leq 2^{k-1} \\
2^{-(k-1)}d(x,0)-1 &\text{, if } 2^{k-1}\leq d(x,0)\leq 2^k \\
2-2^{-k}d(x,0) &\text{, if } 2^k\leq d(x,0)\leq 2^{k+1} \\
0 &\text{, if } 2^{k+1}\leq d(x,0)
\end{cases} .
$$
The formula may look complicated, but drawing a picture should clarify exactly how this function looks like: it is a piecewise linear function of $d(x,0)$ that takes the value $1$ at $2^k$ and vanishes at every other power of $2$. In particular, $\Lambda_k$ is supported on the ring $\mathcal{R}_k$. By Lemma \ref{lm:weighting operator}, the weighting operator $W_{\Lambda_k}:\Lip_0(\mathcal{R}_k)\to\Lip_0(M)$ is a well-defined adjoint operator whose norm is bounded by
$$
\norm{W_{\Lambda_k}} \leq \norm{\Lambda_k}_\infty + \lipnorm{\Lambda_k}\cdot\rad(\mathcal{R}_k) \leq 1 + 2^{-(k-1)}\cdot 2^{k+1} = 5 .
$$
Then we define $T_k:\lipfree{M}\to\lipfree{\mathcal{R}_k}$ as the preadjoint of $W_{\Lambda_k}$. The fact that the $T_k$ are uniformly bounded is one of the keys of this theorem. Note where the trick lies: if the radius of $\mathcal{R}_k$ is large then the Lipschitz constant of $\Lambda_k$ is small, and vice versa, so they cancel out for all $k$.

We will first prove that $T_k$ satisfy the right bound in \eqref{eq:kalton decomposition operators} for some $C$. To see that, fix $\mu\in\lipfree{M}$ and choose functions $f_k\in B_{\Lip_0(\mathcal{R}_k)}$ that norm $T_k\mu$, that is, such that
$$
\norm{T_k\mu} = \duality{f_k,T_k\mu} = \duality{W_{\Lambda_k}f_k,\mu} .
$$
Put $g_k=W_{\Lambda_k}f_k\in\Lip_0(M)$ and note that the Lipschitz constants
$$
\lipnorm{g_k} \leq \norm{W_{\Lambda_k}}\lipnorm{f_k}\leq 5
$$
are uniformly bounded. Then we have
$$
\sum_{k=-n}^n \norm{T_k\mu} = \sum_{k=-n}^n \duality{g_k,\mu} = \duality{\sum_{k=-n}^n g_k,\mu} \leq \lipnorm{\sum_{k=-n}^n g_k}\cdot\norm{\mu}
$$
so it suffices to show that the Lipschitz constant of the functions $\sum_{k=-n}^n g_k$ is uniformly bounded by some $C$. To see this, split this sum into two terms as
$$
\sum_{k=-n}^n g_k = \sum_{\substack{k=-n \\ k\text{ even}}}^n g_k + \sum_{\substack{k=-n \\ k\text{ odd}}}^n g_k
$$
and let us check that each of the two terms has a uniformly bounded Lipschitz constant.

The crucial observation is that each term is a sum of disjointly supported functions: $g_k$ is supported on $\mathcal{R}_k$ and both families of rings $\set{\mathcal{R}_k:k\text{ even}}$ and $\set{\mathcal{R}_k:k\text{ odd}}$ are non-overlapping (except at the borders, where the $g_k$ vanish). This allows us to employ another common trick: we express the sum in terms of maxima of Lipschitz functions, an operation that, unlike sums, preserves Lipschitz constants in the sense that $\lipnorm{\max\set{f,g}}\leq\max\set{\lipnorm{f},\lipnorm{g}}$ (see e.g. \cite[Proposition 1.32]{Weaver2}). Indeed, let $g_k^+=\max\set{g_k,0}$ and $g_k^-=\max\set{-g_k,0}$ be the positive and negative parts of $g_k$, with $g_k=g_k^+-g_k^-$. Then
$$
\sum_{\substack{k=-n \\ k\text{ even}}}^n g_k = \sum_{\substack{k=-n \\ k\text{ even}}}^n g_k^+ - \sum_{\substack{k=-n \\ k\text{ even}}}^n g_k^- = \max_{\substack{k=-n,\ldots,n \\ k\text{ even}}} g_k^+ - \max_{\substack{k=-n,\ldots,n \\ k\text{ even}}} g_k^-
$$
is the sum of two functions whose Lipschitz constant is at most $\max_k\lipnorm{g_k^\pm}\leq\max_k\lipnorm{g_k}\leq 5$, so its Lipschitz constant is at most $10$. The same holds for the sum with odd $k$, of course, so we conclude that $\lipnorm{\sum_{k=-n}^n g_k}\leq 20$ for all $n$, and thus the bound in \eqref{eq:kalton decomposition operators} holds for $C=20$.

Finally, we prove the left identity in \eqref{eq:kalton decomposition operators}. The right bound shows that the sum $\sum_{k\in\ZZ} T_k\mu$ converges absolutely so, in order to prove that the limit is $\mu$, it now suffices to show that it converges \textit{weakly} to $\mu$. That is, for fixed $\mu\in\lipfree{M}$ and $f\in\Lip_0(M)$, we have to show that $\lim_n\duality{f,\sum_{k=-n}^n T_k\mu}=\duality{f,\mu}$. But
$$
\duality{f,\sum_{k=-n}^n T_k\mu} = \sum_{k=-n}^n \duality{f,T_k\mu} = \sum_{k=-n}^n \duality{W_{\Lambda_k}f,\mu} = \duality{\sum_{k=-n}^n W_{\Lambda_k}f,\mu}
$$
so it suffices to show that the series $\sum_{k=-n}^n W_{\Lambda_k}f$ converges weak$^*$ to $f$. The same argument as above, splitting this sum into two terms consisting of non-overlapping functions, proves that the Lipschitz constant of $\sum_{k=-n}^n W_{\Lambda_k}f$ is uniformly bounded by $4\max_k\lipnorm{W_{\Lambda_k}f}\leq 20\lipnorm{f}$. Thus, since the weak$^*$ topology of $\Lip_0(M)$ agrees with the pointwise topology on bounded sets, weak$^*$ convergence is equivalent to pointwise convergence, and so we just need to verify that
$$
\lim_n\sum_{k=-n}^n W_{\Lambda_k}f(x)=f(x)
$$
for all $x\in M$. This is more or less obvious from the definition of $\Lambda_k$ but can also be checked by routine computation. Indeed, equality holds for $x=0$ as all functions vanish at that point, and it holds elsewhere because the functions $\Lambda_k,k\in\ZZ$ are a partition of unity in $M\setminus\set{0}$.
This finishes our proof.
\end{proof}

As an immediate consequence of Theorem \ref{th:kalton decomposition operators}, we obtain a general relation between Lipschitz-free spaces combining complementation and $\ell_1$ sums, hence suitable for use with Pe\l czy\'nski's method. Interestingly, Kalton's original formulation did not mention complementation, only isomorphic containment.

\begin{corollary}[Kalton]
\label{cr:kalton decomposition rings}
$\displaystyle \lipfree{M}\compl\pare{\bigoplus_{k\in\ZZ}\lipfree{\mathcal{R}_k}}_{\ell_1}$.
\end{corollary}

\begin{proof}
Once again, we define back-and-forth operators. Set
\begin{align*}
T:\lipfree{M}\to\pare{\bigoplus_{k\in\ZZ}\lipfree{\mathcal{R}_k}}_{\ell_1} \qquad&,\qquad T\mu=(T_k\mu)_{k\in\ZZ} \\
S:\pare{\bigoplus_{k\in\ZZ}\lipfree{\mathcal{R}_k}}_{\ell_1}\to\lipfree{M} \qquad&,\qquad S((\mu_k)_{k\in\ZZ})=\sum_{k\in\ZZ}\mu_k
\end{align*}
where $T_k$ are as in Theorem \ref{th:kalton decomposition operators}. Clearly $\norm{S}\leq 1$, and \eqref{eq:kalton decomposition operators} asserts precisely that $\norm{T}\leq C$ and that $ST$ is the identity on $\lipfree{M}$. Thus, by Lemma \ref{lm:projection}, $TS$ is a projection from $\pare{\bigoplus_{k\in\ZZ}\lipfree{\mathcal{R}_k}}_{\ell_1}$ onto a subspace $C$-isomorphic to $\lipfree{M}$.
\end{proof}

In Corollary \ref{cr:kalton decomposition rings}, one may replace $\mathcal{R}_k$ with any subset of $M$ containing it, for instance the ball $B(0,2^{k+1})$: the operator $T$ is still well-defined, by canonically viewing $\lipfree{\mathcal{R}_k}$ as a subspace of $\lipfree{B(0,2^{k+1})}$, and of course the same holds for $S$. One may also replace the two-sided sum $\bigoplus_{k=-\infty}^\infty\lipfree{B(0,2^k)}$ with the one-sided sum $\bigoplus_{k=1}^\infty\lipfree{B(0,2^k)}$ by considering an operator $T$ whose first coordinate takes $\mu$ to $\sum_{k\leq 0}T_k\mu$. Most applications of Kalton's decomposition theorem use these formulations with balls instead of rings.

Kalton actually went further and showed that the isomorphism and complementation constants can be improved to be as close to $1$ as desired, by means of a clever averaging technique \cite[Proposition 4.3]{Kalton}. While we will not need any such quantitative statement for the remainder of this paper, we include Kalton's argument here for illustration and for future reference.

\begin{theorem}[Kalton]
\label{th:kalton decomposition premium}
For each $n\in\NN$, let $M_n$ be any closed subset such that
$$
\set{x\in M \,:\, 2^{-n}\leq d(x,0)\leq 2^n} \cup \set{0} \subset M_n .
$$
Then, for every $\ep>0$, $\lipfree{M}$ is $(1+\ep)$-isomorphic to a $(1+\ep)$-complemented subspace of $\pare{\bigoplus_{n=1}^\infty \lipfree{M_n}}_{\ell_1}$.
\end{theorem}

\begin{proof}
Fix integers $m,r\geq 2$ to be determined later. For $j=0,1,\ldots,m-1$ and $k\in\ZZ$, set
$$
A_{j,k} = (mk+j)r + \set{1,\ldots,(m-1)r} \qquad\text{and}\qquad B_j=\ZZ\setminus\bigcup_{k\in\ZZ}A_{j,k} .
$$
That is, $A_{j,k}$ are blocks of $(m-1)r$ consecutive integers. For a fixed value of $j$, blocks with consecutive values of $k$ are separated by gaps of length $r$, and $B_j$ is the union of those gaps. Different values of $j$ give shifted versions of $A_{j,k}$ and $B_j$, and the $B_j$ form a partition of $\ZZ$.

Consider moreover the rings
$$
\mathbf{R}_{j,k} = \set{x\in M \,:\, 2^{\min A_{j,k}-1}\leq d(x,0)\leq 2^{\max A_{j,k}+1}} \cup \set{0} .
$$
and define operators $V_{j,k}:\lipfree{M}\to\lipfree{\mathbf{R}_{j,k}}$ by
$$
V_{j,k}\mu = \sum_{n\in A_{j,k}} T_n\mu
$$
where $T_n$ are the operators from Theorem \ref{th:kalton decomposition operators}.
Note that, for fixed $j$, the rings $\mathbf{R}_{j,k}\setminus\set{0}$ satisfy the exponential separation condition of Lemma \ref{lm:exponential separation} with constant $2^{r-1}$: indeed, the gaps between any two sets $A_{j,k}$ for different $k$ contain at least $r$ integers, hence
$$
(\max A_{j,k}+1) + (r-1) \leq (\min A_{j,k'}-1)
$$
for $k<k'$. Therefore the rings $\mathbf{R}_{j,k}$, for fixed $j$ and varying $k$, are well-separated with respect to the base point with constant $(2^{r-1}+1)/(2^{r-1}-1)$, and Proposition \ref{pr:well separated} (specifically, its last assertion) implies that
$$
\sum_{k\in\ZZ}\norm{V_{j,k}\mu} \leq \frac{2^{r-1}+1}{2^{r-1}-1}\norm{\sum_{k\in\ZZ}V_{j,k}\mu} .
$$

Next, fix a two-sided sequence $(n_i)_{i\in\ZZ}$ consisting of different natural numbers chosen as follows: given $i=mk+j$ with $k\in\ZZ$ and $0\leq j<m$, $n_i$ has to be large enough that
$$
A_{j,k} \subset \set{-n_i+1,-n_i+2,\ldots,n_i-2,n_i-1} ,
$$
that is, $\min A_{j,k}-1\geq -n_i$ and $\max A_{j,k}+1\leq n_i$.
Our choice of $n_i$ ensures that $\mathbf{R}_{j,k}\subset M_{n_{mk+j}}$, so we can see $V_{j,k}$ as an operator into $\lipfree{M_{n_{mk+j}}}$.
Set $Y=\pare{\bigoplus_{n=1}^\infty\lipfree{M_n}}_{\ell_1}$ and, for $0\leq j<m$, define operators $W_j:\lipfree{M}\to Y$ by taking
$$
W_j\mu = (v_n)_{n\in\NN} \qquad\text{where}\qquad v_n = \begin{cases} V_{j,k}\mu &\text{, if $n=n_{mk+j}$ for some $k$} \\ 0 &\text{, otherwise} \end{cases} .
$$
Then, for every $\mu\in\lipfree{M}$, we have
\begin{align*}
\norm{W_j\mu} = \sum_{k\in\ZZ}\norm{V_{j,k}\mu} &\leq \frac{2^{r-1}+1}{2^{r-1}-1}\norm{\sum_{k\in\ZZ}V_{j,k}\mu} \\
&= \frac{2^{r-1}+1}{2^{r-1}-1}\norm{\mu-\sum_{n\in B_j}T_n\mu} \leq \frac{2^{r-1}+1}{2^{r-1}-1}\pare{\norm{\mu}+\sum_{n\in B_j}\norm{T_n\mu}} .
\end{align*}
Now set $S=\frac{1}{m-1}(W_0+\ldots+W_{m-1}):\lipfree{M}\to Y$. Then
\begin{align*}
\norm{S\mu} \leq \frac{1}{m-1}\sum_{j=0}^{m-1}\norm{W_j\mu} &\leq \frac{1}{m-1}\frac{2^{r-1}+1}{2^{r-1}-1}\pare{m\norm{\mu}+\sum_{j=0}^{m-1}\sum_{n\in B_j}\norm{T_k\mu}} \\
&= \frac{1}{m-1}\frac{2^{r-1}+1}{2^{r-1}-1}\pare{m\norm{\mu}+\sum_{k\in\ZZ}\norm{T_k\mu}} \leq \frac{m+C}{m-1}\frac{2^{r-1}+1}{2^{r-1}-1}\norm{\mu}
\end{align*}
where $C$ is as in \eqref{eq:kalton decomposition operators}, using the fact that the $B_j$ are a partition of $\ZZ$. Thus, by initially choosing $m$ and $r$ appropriately, we can guarantee that $\norm{S}\leq 1+\ep$.

Finally, define $\Sigma:Y\to\lipfree{M}$ by $\Sigma(v_n)=\sum_nv_n$. Clearly $\norm{\Sigma}=1$, and
$$
\Sigma(S\mu) = \frac{1}{m-1}\sum_{j=0}^{m-1}\sum_{k\in\ZZ} V_{j,k}\mu = \sum_{n\in\ZZ} T_n\mu = \mu
$$
as each $n\in\ZZ$ appears in exactly $m-1$ of the sets $A_{j,k}$ (and one of the sets $B_j$). Thus $\Sigma S$ is the identity and, by Lemma \ref{lm:projection}, $S\Sigma$ is a projection from $Y$ onto its subspace $S(Y)$, which is $(1+\ep)$-isomorphic to $\lipfree{M}$.
\end{proof}

\section{Kaufmann's theorem}
\label{sec:kaufmann}

Part of the appeal of Kalton's decomposition theorem is that it is valid for any metric space $M$. But its conclusion can be strengthened considerably when we place additional regularity restrictions on $M$, for instance when we consider Lipschitz-free spaces over Banach spaces. As metric spaces, Banach spaces ``look the same'' at every point and at every scale; in technical terms, they are (metrically) homogeneous and self-similar. In \cite{Kaufmann}, Kaufmann showed how to exploit these facts to obtain the following results.

\begin{theorem}[Kaufmann]
\label{th:kaufmann}
Let $X$ be a Banach space. Then $\lipfree{X}$ is isomorphic to $\lipfree{B_X}$ and to $\pare{\bigoplus_\NN\lipfree{X}}_{\ell_1}$.
\end{theorem}

The proof of Theorem \ref{th:kaufmann} relies on the existence of certain simple extension operators for subsets of $X$ like balls and systems of rings. We single out the most well known of these as a separate lemma: balls in Banach spaces are always $2$-Lipschitz retracts (and hence, by Proposition \ref{pr:retraction}, admit extension operators). 

\begin{lemma}
\label{lm:radial projection}
Let $X$ be a Banach space. Then the \emph{radial projection}
$$
r(x) = \begin{cases}
x &\text{, if $\norm{x}\leq 1$} \\
\frac{x}{\norm{x}} &\text{, if $\norm{x}\geq 1$}
\end{cases}
$$
is a $2$-Lipschitz retraction of $X$ onto $B_X$.
\end{lemma}

\begin{proof}
It is clear that $r$ is a retraction onto $B_X$, so we only need to check that it is $2$-Lipschitz. Let $x,y\in X$. If $x\in B_X$ and $y\notin B_X$ then
$$
\norm{r(x)-r(y)} = \norm{x-\frac{y}{\norm{y}}} \leq \norm{x-y} + \norm{y-\frac{y}{\norm{y}}}
$$
and
$$
\norm{y-\frac{y}{\norm{y}}} = \norm{y}-1 \leq \norm{y}-\norm{x} \leq \norm{y-x}
$$
so $\norm{r(x)-r(y)}\leq 2\norm{x-y}$. If neither $x$ nor $y$ belong to $B_X$ and $\norm{x}\leq\norm{y}$, then
\begin{align*}
\norm{r(x)-r(y)} &= \norm{\frac{x}{\norm{x}}-\frac{y}{\norm{y}}} \leq \norm{\frac{x}{\norm{x}}-\frac{x}{\norm{y}}} + \norm{\frac{x}{\norm{y}}-\frac{y}{\norm{y}}}
= 1-\frac{\norm{x}}{\norm{y}} + \frac{\norm{x-y}}{\norm{y}} \\
&= \frac{\norm{y}-\norm{x}+\norm{x-y}}{\norm{y}}
\leq \frac{2\norm{x-y}}{\norm{y}} \leq 2\norm{x-y} .
\end{align*}
Finally, if $x,y\in B_X$ then of course $r(x)-r(y)=x-y$.
\end{proof}

Of course, one can similarly define the radial projection onto any closed ball in $X$ and it will still be a $2$-Lipschitz retraction. Kaufmann's theorem can now be proved using the associated extension operator and several variations thereof. In its proof, we will finally use Pe\l czy\'nski's theorem.

\begin{proof}[Proof of Theorem \ref{th:kaufmann}]
By Corollary \ref{cr:kalton decomposition rings}, $\lipfree{X}\compl\pare{\bigoplus_{k\in\ZZ}\lipfree{\mathcal{R}_k}}_{\ell_1}$. Now, in a self-similar space like a Banach space, all rings $\mathcal{R}_k$ are similar to each other: they are all just rescaled versions of a common ``unit ring'' $\mathcal{R}=\mathcal{R}_0$. Since Lipschitz-free spaces are isometrically invariant under rescaling of the metric space, we have
$$
\pare{\bigoplus_{k\in\ZZ}\lipfree{\mathcal{R}_k}}_{\ell_1} \equiv \pare{\bigoplus_{k\in\ZZ}\lipfree{\mathcal{R}}}_{\ell_1} \equiv \pare{\bigoplus_{k\in\ZZ}\lipfree{\mathcal{R}_{3k}}}_{\ell_1} .
$$
The point of choosing one out of each three rings is similar as the even/odd splitting in the previous section: this sequence of rings is pairwise disjoint, but, by taking only one out each three instead of two, it now moreover satisfies the exponential separation hypothesis of Lemma \ref{lm:exponential separation} with $C=2$. Hence, the rings $\mathcal{R}_{3k}$ are well-separated with constant $\frac{2+1}{2-1}=3$ and, by Proposition \ref{pr:well separated},
$$
\lipfree{X} \compl \pare{\bigoplus_{k\in\ZZ}\lipfree{\mathcal{R}_{3k}}}_{\ell_1} \sim \mathcal{F}\pare{\bigcup_{k\in\ZZ}\mathcal{R}_{3k}} .
$$

Next, we will show that $\lipfree{X}\sim\pare{\bigoplus_\NN\lipfree{\mathcal{R}}}_{\ell_1}$; this will imply, in particular, that $\lipfree{X}$ is isomorphic to its $\ell_1$ sum. In order to do that, we will construct a pointwise continuous extension operator
$$
E: \Lip_0\pare{\bigcup_{k\in\ZZ}\mathcal{R}_{3k}} \to \Lip_0(X) .
$$
This is enough: indeed, by Proposition \ref{pr:extension operator} we deduce that $\mathcal{F}\pare{\bigcup_{k\in\ZZ}\mathcal{R}_{3k}}\compls\lipfree{X}$, thus
$$
\lipfree{X}\compl\pare{\bigoplus_\NN\lipfree{\mathcal{R}}}_{\ell_1}\compl\lipfree{X}
$$
and, since $\pare{\bigoplus_\NN\lipfree{\mathcal{R}}}_{\ell_1}$ is clearly isomorphic to its countable $\ell_1$ sum, our claim will follow from Pe\l czy\'nski's Theorem \ref{th:pelczynski}.
The extension operator $E$ is best described as ``extending affinely across gaps in rays'', where by rays we mean the sets $\set{ax:a>0}$ for $x\in X$, $x\neq 0$. The rigorous definition and verification that $E$ is really an extension operator is a bit tedious and will take about one page; we include it here for completeness anyway, but we recommend the reader to skip it if they are willing to trust us.

In order to define $E$ formally, first note that
$$
X \setminus \pare{\bigcup_{k\in\ZZ}\mathcal{R}_{3k}} = \bigcup_{k\in\ZZ}\set{x\in M \,:\, 2^{3k+1}<\norm{x}<2^{3k+2}}
$$
is a union of separate ring gaps. Given $f\in\Lip_0(\bigcup_{k\in\ZZ}\mathcal{R}_{3k})$, we define $Ef$ on the gap $G_n=\set{x\in M \,:\, 2^n\leq\norm{x}\leq 2^{n+1}}$ as
$$
Ef(x) = \frac{\norm{x}-2^n}{2^n} f\pare{2^{n+1}\frac{x}{\norm{x}}} + \frac{2^{n+1}-\norm{x}}{2^n} f\pare{2^n\frac{x}{\norm{x}}}
$$
(here, $2^n\frac{x}{\norm{x}}$ and $2^{n+1}\frac{x}{\norm{x}}$ are the endpoints of the gap in the ray determined by $x$, and this formula agrees with $f(x)$ at these two points). It is clear that $E$ is pointwise continuous, so we only need to check that it is bounded.

Let us compute the Lipschitz constant of $Ef$ restricted to the ring $G_n$. Fix $x,y\in G_n$, then
\begin{align*}
Ef(x)-Ef(y) &= \underbrace{\frac{\norm{x}-2^n}{2^n} f\pare{2^{n+1}\frac{x}{\norm{x}}} - \frac{\norm{y}-2^n}{2^n} f\pare{2^{n+1}\frac{y}{\norm{y}}}}_\text{first term} \\
&\qquad + \underbrace{\frac{2^{n+1}-\norm{x}}{2^n} f\pare{2^n\frac{x}{\norm{x}}} - \frac{2^{n+1}-\norm{y}}{2^n} f\pare{2^n\frac{y}{\norm{y}}}}_\text{second term} .
\end{align*}
We estimate both terms separately. The first one can be written, by adding and subtracting an intermediate term, as
$$
\underbrace{\pare{\frac{\norm{x}}{2^n}-1}}_{\leq 1}\pare{f\pare{2^{n+1}\frac{x}{\norm{x}}}-f\pare{2^{n+1}\frac{y}{\norm{y}}}} + \underbrace{\pare{\pare{\frac{\norm{x}}{2^n}-1}-\pare{\frac{\norm{y}}{2^n}-1}}}_{\abs{\cdot}\leq\frac{\norm{x-y}}{2^n}} \underbrace{f\pare{2^{n+1}\frac{y}{\norm{y}}}}_{\abs{\cdot}\leq 2^{n+1}\lipnorm{f}} ,
$$
whose absolute value is at most
$$
\lipnorm{f}\cdot 2\norm{\frac{2^nx}{\norm{x}}-\frac{2^ny}{\norm{y}}} + 2\lipnorm{f}\norm{x-y} .
$$
Now we just need to notice that the map $x\mapsto 2^nx/\norm{x}$ is the radial projection of $G_n$ onto the ball $2^nB_X$, which is $2$-Lipschitz (alternatively, we may repeat the computations from Lemma \ref{lm:radial projection}). So, all in all, we get that the first term is bounded by $6\lipnorm{f}\norm{x-y}$.

For the second term, we proceed similarly. We express it as
$$
\frac{2^{n+1}-\norm{x}}{2^n} \pare{f\pare{2^n\frac{x}{\norm{x}}}-f\pare{2^n\frac{y}{\norm{y}}}} + \pare{\frac{2^{n+1}-\norm{x}}{2^n} - \frac{2^{n+1}-\norm{y}}{2^n}}f\pare{2^n\frac{y}{\norm{y}}}
$$
which, by similar computations, has absolute value at most
$$
1\cdot\lipnorm{f}\norm{\frac{2^nx}{\norm{x}}-\frac{2^ny}{\norm{y}}} + \frac{\norm{x-y}}{2^n}\cdot 2^n\lipnorm{f} \leq 3\lipnorm{f}\norm{x-y} .
$$
Putting it all together, we conclude $\abs{Ef(x)-Ef(y)}\leq 9\lipnorm{f}\norm{x-y}$ for $x,y\in G_n$.

Finally, in order to extend the Lipschitz estimate to all of $X$, we use yet another common trick that is available in geodesic metric spaces. Let $x,y\in X$, and consider the linear segment $S$ joining $x$ and $y$. Regardless of the location of $x$ and $y$, this segment intersects rings $\mathcal{R}_{3k}$ and gaps $G_n$ successively. Suppose first that $S$ does not contain the origin. Then there exists a finite sequence of points $p_0=x, p_1, \ldots, p_l=y$ along $S$, in that order, such that the segment between $p_{i-1}$ and $p_i$ is contained either in a ring $\mathcal{R}_{3k}$ or in a gap $G_n$. In both cases, we have $\abs{Ef(p_{i-1})-Ef(p_i)}\leq 9\lipnorm{f}\norm{p_{i-1}-p_i}$ (in the first case, we may even remove the constant $9$). Therefore
$$
\abs{Ef(x)-Ef(y)} \leq \sum_{i=1}^l \abs{Ef(p_i)-Ef(p_{i-1})} \leq 9\lipnorm{f}\sum_{i=1}^l\norm{p_i-p_{i-1}} = 9\lipnorm{f}\norm{x-y} .
$$
If $S$ contains the origin, then we may use the same reasoning with countably many points $p_i$ instead of finitely many, having $0$ as an accumulation point. Thus $Ef$ is $9\lipnorm{f}$-Lipschitz on $X$ and we conclude that $\norm{E}\leq 9$. This ends our proof that $\lipfree{X}$ is isomorphic to $\pare{\bigoplus_\NN\lipfree{\mathcal{R}}}_{\ell_1}$.

It remains to be shown that $\lipfree{X}\sim\lipfree{B_X}$. We will actually show that $\lipfree{B_X}\sim\pare{\bigoplus_\NN\lipfree{\mathcal{R}}}_{\ell_1}$, using almost the same argument as above. We have $\lipfree{B_X}\compls\lipfree{X}$ by Lemma \ref{lm:radial projection} and Propositions \ref{pr:retraction} and \ref{pr:extension operator}. Since the rings $\mathcal{R}_{3k}$ are well-separated, we have
$$
\lipfree{B_X} \compls \lipfree{X} \sim \pare{\bigoplus_\NN\lipfree{\mathcal{R}}}_{\ell_1} \equiv \pare{\bigoplus_{k\in\NN}\lipfree{\mathcal{R}_{-3k}}}_{\ell_1} \sim \mathcal{F}\pare{\bigcup_{k\in\NN}\mathcal{R}_{-3k}} .
$$
That is, now we only consider the rings $\mathcal{R}_{3k}$ for negative $k$, which are all contained in $\frac{1}{4}B_X$. Then we define a pointwise continuous extension operator
$$
E: \Lip_0\pare{\bigcup_{k\in\NN}\mathcal{R}_{-3k}} \to \Lip_0(\tfrac{1}{4}B_X)
$$
using the same formula and principle as above, extending functions independently in each gap between the rings $\mathcal{R}_{-3k}$. This yields
$$
\mathcal{F}\pare{\bigcup_{k\in\NN}\mathcal{R}_{-3k}} \compls \lipfree{\tfrac{1}{4}B_X} \equiv \lipfree{B_X}
$$
which allows us to use Pe\l czy\'nski's theorem to finish the proof.
\end{proof}

In the finite-dimensional case, Theorem \ref{th:kaufmann} has the following consequence.

\begin{corollary}[Kaufmann]
\label{cr:kaufmann}
If $M\subset\RR^n$ has non-empty interior then $\lipfree{M}\sim\lipfree{\RR^n}$.
\end{corollary}

\begin{proof}
By assumption, $M$ contains a closed ball $B$ of positive radius, and $\lipfree{B}\sim\lipfree{\RR^n}$ by Theorem \ref{th:kaufmann}. On the other hand, since the ambient space is a finite-dimensional Banach space, we have
$$
\lipfree{\RR^n}\sim\lipfree{B}\compls\lipfree{M}\compls\lipfree{\RR^n}
$$
by Propositions \ref{pr:finite dimension} and \ref{pr:extension operator}. Since $\lipfree{\RR^n}$ is isomorphic to its $\ell_1$ sum, also by Theorem \ref{th:kaufmann}, we may apply Pe\l czy\'nski's theorem to conclude that $\lipfree{M}\sim\lipfree{\RR^n}$.
\end{proof}

The curious reader may wonder what the situation is regarding other familiar Banach space shapes, such as the sphere $S_X$. In the finite-dimensional case, it is not very hard to check that $\lipfree{S_{\RR^n}}\sim\lipfree{\RR^{n-1}}$ for $n\geq 2$, using the fact that $S_{\RR^n}$ is locally bi-Lipschitz equivalent to $\RR^{n-1}$, together with compactness, and applying Corollary \ref{cr:kaufmann} (this fact was first stated explicitly in \cite{AACD3}, but all of the reasoning behind is already essentially contained in Kaufmann's paper \cite{Kaufmann}). In the infinite-dimensional case, Candido and Kaufmann proved in \cite{CandidoKaufmann} that $\lipfree{S_X}\sim\lipfree{X}$ whenever $X$ is isomorphic to its hyperplanes. Although the proof is simple and follows ideas related to those developed here, we omit it from this paper and instead encourage the interested reader to consult the original. To the best of our knowledge, it is currently unknown whether the hyperplane condition can be dropped.

\section{Lipschitz spaces in $\RR^n$}
\label{sec:Rn}

We will now analyze Lipschitz and Lipschitz-free spaces over subsets of $\RR^n$ in more detail. If $M\subset\RR^n$ is large enough, namely if it has non-empty interior, then $\lipfree{M}$ is isomorphic to $\lipfree{\RR^n}$ by Corollary \ref{cr:kaufmann}. Can we improve on this result and obtain a weaker condition on $M$ guaranteeing that it is ``$n$-dimensional enough'' to have $\lipfree{M}\sim\lipfree{\RR^n}$? Specifically, by analogy with Godard's Theorem \ref{th:godard} for dimension $1$, where null/positive measure is the distinguishing factor, we ask the following:
if $M\subset\RR^n$ has positive $n$-dimensional Lebesgue measure, is $\lipfree{M}\sim\lipfree{\RR^n}$?
As far as we know, this is still an open question. However, we will be able to give a positive answer to the (weaker) question obtained by replacing Lipschitz-free spaces with Lipschitz spaces.

We already have most of the ingredients needed to answer that question. The only thing missing is the next lemma, that allows us to recover a Lipschitz space from the Lipschitz spaces over a sequence of increasingly dense subsets.

\begin{lemma}
\label{lm:density}
Let $(M_n)$ be a sequence of subsets of $M$ containing $0$ and with the following property: for every $x\in M$ there exist $x_n\in M_n$ such that $x_n\to x$. Then $\Lip_0(M)$ is isometric to a $1$-complemented subspace of $\pare{\bigoplus_n\Lip_0(M_n)}_{\ell_\infty}$.
\end{lemma}

\begin{proof}
Denote $Z=\pare{\bigoplus_n\Lip_0(M_n)}_{\ell_\infty}$, and define an operator $T:\Lip_0(M)\to Z$ by $Tf=(f\restrict_{M_n})$. $T$ is clearly well-defined and has norm $1$.

For the opposite direction, fix a free ultrafilter $\mathcal{U}$ on $\NN$, and consider the following operator $S:Z\to\Lip_0(M)$. Given $\mathbf{f}=(f_n)\in Z$, we define the function $F=S\mathbf{f}$ at each $x\in M$ by choosing a sequence $(x_n)$ as in the lemma statement, with $x_n\in M_n$ and $x_n\to x$, and setting $F(x)=\lim_{n,\mathcal{U}} f_n(x_n)$. Note that $f_n(0)=0$ for all $n$, so
$$
\abs{f_n(x_n)}\leq\lipnorm{f_n}d(x_n,0)\leq\norm{\mathbf{f}}d(x_n,0) .
$$
Since $x_n$ converges, this value is bounded, therefore $\set{f_n(x_n)}$ is a relatively compact subset of $\RR$ and the limit $F(x)$ exists. Now observe that, given $x,y\in M$ and suitable sequences $(x_n),(y_n)$ converging to them, we have
$$
\abs{F(x)-F(y)} = \lim_{n,\mathcal{U}} \abs{f_n(x_n)-f_n(y_n)} \leq \lim_{n,\mathcal{U}} \lipnorm{f_n}d(x_n,y_n) \leq \norm{\mathbf{f}} d(x,y) .
$$
On one hand, by taking $x=y$ this shows that the value of $F(x)$ does not depend on the particular choice of the sequence $(x_n)$, so $F(x)$ is well-defined; in particular, $F(0)=0$ by using the constant sequence $(0)$. On the other hand, this also proves that $\lipnorm{F}\leq\norm{\mathbf{f}}$. Since $S$ is clearly linear, we conclude that $S$ is indeed an operator into $\Lip_0(M)$ with $\norm{S}\leq 1$.

It is clear from the definitions that $STf=f$ for all $f\in\Lip_0(M)$, so $ST$ is the identity. Since $S$ and $T$ are both non-expansive, they must be isometries and, as in Lemma \ref{lm:projection}, $TS$ is a norm-one projection of $Z$ onto $T(\Lip_0(M))\equiv\Lip_0(M)$.
\end{proof}

Most of our results up to this point have been stated in terms of Lipschitz-free spaces, but taking adjoints shows that they hold for Lipschitz spaces as well. However, our proof of Lemma \ref{lm:density} is only valid for Lipschitz spaces: we cannot guarantee the existence of preadjoints unless we show that the operator $S$ is pointwise continuous, which seems hopeless because it is not given by a constructive formula (its existence ultimately relies on the axiom of choice). In fact, \textit{Lemma \ref{lm:density} fails for Lipschitz-free spaces}. For an easy counterexample, let $M=\RR$ and $M_n=\frac{1}{n}\ZZ$. They obviously satisfy the hypotheses but, by Theorem \ref{th:godard}, $\lipfree{M}\equiv L_1$ cannot embed into $\pare{\bigoplus_n\lipfree{M_n}}_{\ell_1}\equiv\pare{\bigoplus_\NN\ell_1}_{\ell_1}\equiv\ell_1$.

If we admit our defeat (for now) and restrict our attention to Lipschitz spaces, we can already give a positive answer to the question above. As in Section \ref{sec:kaufmann}, our argument will make heavy use of the particular properties of Banach spaces as metric spaces: homogeneity and self-similarity.

\begin{theorem}[Aliaga]
\label{th:aliaga}
If $M\subset\RR^n$ has positive measure then $\Lip_0(M)\sim\Lip_0(\RR^n)$.
\end{theorem}

\begin{proof}
By Lebesgue's density theorem, almost every point of $M$ is a point of density so, in particular, we may find a sequence $(p_n)$ of points of density of $M$ that converges to some $p\in M$. By passing to a subsequence if necessary, we may assume that $d(p_n,p)$ decreases exponentially; for instance, $d(p_{n+1},p)\leq\frac{1}{4}d(p_n,p)$. Since each $p_n$ is a point of density, we may choose for each $n$ a positive radius $r_n\leq\frac{1}{2}d(p_n,p)$ such that the ball $B_n=B(p_n,r_n)$ satisfies
$$
\frac{\lambda(B_n\cap M)}{\lambda(B_n)} \geq 1-\frac{1}{n}
$$
where $\lambda$ denotes $n$-dimensional Lebesgue measure. By our exponential choice, the balls $B_n$ are well-separated with respect to $p$: indeed, if $x\in B_n$, $y\in B_m$ with $m>n$ then
$$
d(x,p) \geq d(p_n,p) - r_n \geq \tfrac{1}{2}d(p_n,p) \geq 2d(p_m,p) \geq \tfrac{4}{3}(d(p_m,p)+r_m) \geq \tfrac{4}{3}d(y,p)
$$
so the balls satisfy the hypothesis of Lemma \ref{lm:exponential separation} with $C=\tfrac{4}{3}$. Consequently, the same holds for the intersections $B_n\cap M$. Therefore
$$
\pare{\bigoplus_{n=1}^\infty \lipfree{B_n\cap M}}_{\ell_1} \compl \mathcal{F}\pare{\bigcup_{n=1}^\infty B_n\cap M\cup\set{p}} \compls \lipfree{M} \compls \lipfree{\RR^n}
$$
using Corollary \ref{cr:well separated 0} and Propositions \ref{pr:finite dimension} and \ref{pr:extension operator}.

Now let $\varphi_n:\RR^n\to\RR^n$ be the affine function that maps $B_n$ onto the unit ball $B(0,1)=B_{\RR^n}$. Then
$$
\frac{\lambda(\varphi(B_n\cap M))}{\lambda(B(0,1))} = \frac{\lambda(B_n\cap M)}{\lambda(B_n)} \geq 1-\frac{1}{n}
$$
so, in particular, the sets $\varphi(B_n\cap M)$ satisfy the conditions of Lemma \ref{lm:density} with respect to the whole unit ball, and we conclude that
$$
\Lip_0(B(0,1)) \compl \pare{\bigoplus_{n=1}^\infty \Lip_0(\varphi_n(B_n\cap M))}_{\ell_\infty} .
$$
Note that the left-hand side is isomorphic to $\Lip_0(\RR^n)$ by Theorem \ref{th:kaufmann}. On the other hand, each $\varphi_n$ is a dilation so $\Lip_0(\varphi_n(B_n\cap M))\equiv\Lip_0(B_n\cap M)$. Putting everything together, we have
$$
\Lip_0(\RR^n) \sim \Lip_0(B_{\RR^n}) \compl \pare{\bigoplus_{n=1}^\infty \Lip_0(B_n\cap M)}_{\ell_\infty} \compl \Lip_0(M) \compl \Lip_0(\RR^n) .
$$
Since $\Lip_0(\RR^n)$ is isomorphic to its countable $\ell_\infty$ sum by Theorem \ref{th:kaufmann}, we may apply Pe\l czy\'nski's theorem to finish.
\end{proof}

In fact, a variation of the same proof allows us to prove another interesting isomorphism of Lipschitz spaces which, in the context of Godard's theorem, generalizes the fact that $\ell_\infty$ and $L_\infty$ are isomorphic. This was first established by Candido, C\'uth and Doucha in \cite[Theorem 1.16]{CCD}.

\begin{theorem}[Candido, C\'uth, Doucha]
\label{th:aliaga ccd}
$\Lip_0(\ZZ^n)$ is isomorphic to $\Lip_0(\RR^n)$.
\end{theorem}

\begin{proof}[Sketch of the proof]
We follow an argument dual to that of Theorem \ref{th:aliaga}; we will omit the numerical details this time. Again, we will choose balls $B_n=B(p_n,r_n)$. In order to guarantee that the $B_n$ are well-separated, this time we pick points $p_n\in M$ such that $d(p_n,0)$ goes to infinity exponentially. If we choose radii $r_n$ that also tend to infinity, then the relative density of $\ZZ^n$ in $B_n$ increases; that is, the subsets $\varphi_n(B_n\cap\ZZ^n)$ of $B(0,1)$ become denser as $n$ increases. Thus we may again use Lemma \ref{lm:density} and finish the proof in the same way as above.
\end{proof}

Note that this proof works for any net in $\RR^n$, not just $\ZZ^n$. More generally, Theorems \ref{th:aliaga} and \ref{th:aliaga ccd} are simply particular cases of the following result from \cite{Aliaga26}, whose proof follows exactly the same argument.

\begin{theorem}[Aliaga]
\label{th:aliaga porous}
If $M\subset\RR^n$ is non-porous then $\Lip_0(M)\sim\Lip_0(\RR^n)$.
\end{theorem}

\begin{definition}
A subset $M$ of $\RR^n$ is \emph{porous} if there exists $\theta\in (0,1)$ such that every ball in $\RR^n$ with radius $r$ contains another ball of radius $\theta r$ that does not intersect $M$.
\end{definition}

We think of the smaller ball of radius $\theta r$ as ``a hole in $M$''. Thus a set is porous if every ball contains a hole of comparable size. All porous sets are meager (i.e. of first Baire category), and examples of non-porous sets include nets and sets of positive measure, so Theorem \ref{th:aliaga porous} really generalizes the previous theorems in this section.

Note that the porosity condition must hold not just for small $r$, but for large $r$ as well! This explains why nets such as $\ZZ^n$ are non-porous in spite of the name perhaps suggesting otherwise: they fail the condition for large $r$. Sets of positive measure, on the other hand, fail the condition for small $r$.

The proof of Theorem \ref{th:aliaga porous} is essentially the same as for Theorems \ref{th:aliaga} and \ref{th:aliaga ccd}: we only need to find a sequence of well-separated balls $B_n$ of $\RR^n$ in which $M$ is increasingly dense so we may apply Lemma \ref{lm:density}, and the rest of the argument remains the same. Finding balls satisfying the density condition is easy, as this simply amounts to negating the definition of porosity (it is enough if e.g. $B_n$ witnesses that $M$ fails to be porous for $\theta=\frac{1}{n}$). The hard part is ensuring that these balls can be chosen so that they are moreover well-separated. In fact, this is always possible as well: the proof is elementary but a bit tedious, so we omit it here and refer the interested reader to \cite[Proposition 2.6]{Aliaga26} instead.

\section*{Acknowledgments}

The contents of this paper correspond approximately to a series of lectures delivered by the author at the Short-term Course in Lipschitz-free Spaces and Metric Geometry hosted at the Institute for Theoretical Sciences at Westlake University, Hangzhou, in July 2026. The author wishes to thank Thierry de Pauw and the rest of the organizing team for their kind invitation, warm welcome and excellent organization.


\end{document}